\documentclass{amsart}
\usepackage{amssymb,amstext,amsmath,amscd,amsthm,amsfonts,enumerate,latexsym, comment}
\usepackage{color}
\usepackage{graphicx}
\usepackage[all]{xy}
\usepackage{hyperref}
\usepackage{float,booktabs} 
\usepackage{tikz-cd}

\theoremstyle{plain}
\newtheorem{thm}{Theorem}[section]
\newtheorem{theorem}[thm]{Theorem}
\newtheorem{prop}[thm]{Proposition}

\newtheorem{lem}[thm]{Lemma}

\newtheorem{cor}[thm]{Corollary}

\newtheorem{claim}{Claim}
\newtheorem*{claim*}{Claim}

\theoremstyle{definition}
\newtheorem{defn}[thm]{Definition}

\newtheorem{rem}[thm]{Remark}

\newtheorem{fact}[thm]{Fact}
\newtheorem{conj}[thm]{Conjecture}
\newtheorem{quest}[thm]{Question}

\newtheorem{setup}[thm]{Setup}

\newtheorem{observation}[thm]{Observation}
\newtheorem*{ai}{AI declaration}

\numberwithin{equation}{thm}

\newcommand{\calR}{\mathcal{R}}

\newcommand{\calT}{\mathcal{T}}

\newcommand{\fka}{\mathfrak{a}}

\newcommand\Ker{\operatorname{Ker}}

\newcommand{\m}{\mathfrak m}

\title{Rossi's conjecture and the ubiquity of Sally modules}

\author{Shinya Kumashiro}
\address{Department of General Education, Osaka Institute of Technology, 5-16-1 Omiya, Asahi-ku, Osaka, 535-8585, Japan}
\email{shinya.kumashiro@oit.ac.jp}

\thanks{2020 {\em Mathematics Subject Classification.} Primary 13A30; Secondary 13C05, 13D40, 13H10.}
\thanks{{\em Key words and phrases.} Rossi's conjecture, reduction number, Sally module, Hilbert coefficients, Cohen--Macaulay ring.}
\thanks{Kumashiro was supported by JSPS KAKENHI Grant Number JP24K16909.}

\begin{document}

\begin{abstract}
We prove Rossi's conjecture on reduction numbers in equicharacteristic zero. We also characterize, up to the addition of a graded free summand, the graded modules over a polynomial ring that can be realized as Sally modules. As an application, we study the possible tuples of higher Hilbert coefficients. When the Sally module has rank one, the results of Goto, Nishida and Ozeki imply that the number of possible tuples equals the dimension $d$ of the ring.  We show that in every higher rank, this number grows faster than any polynomial in $d$.
\end{abstract}

\maketitle


\section{Introduction}

This paper has two main objectives. The first is to prove \emph{Rossi's conjecture} on reduction numbers in equicharacteristic zero.

Let $(A,\m,k)$ be a Cohen--Macaulay local ring of dimension $d\geq 1$ with infinite residue field $k$, and let $I$ be an $\m$-primary ideal of $A$. For a minimal reduction $Q$ of $I$, the \emph{reduction number} of $I$ with respect to $Q$ is defined by
\[
 r_Q(I):=\min\{n\geq 0\mid I^{n+1}=QI^n\}.
\]
We denote by $e_i(I)$ the $i$th Hilbert coefficient of $I$ and by $\ell_A(-)$ the length of an $A$-module. Let $t$ be an indeterminate over $A$.

The reduction number plays an important role in the study of Hilbert functions and blowup algebras. Indeed, the Rees algebra $A[It]$ is a finitely generated graded module over $A[Qt]$, and $r_Q(I)$ is the largest degree of an element in a minimal homogeneous generating set of $A[It]$ as an $A[Qt]$-module.

Since $r_Q(I)$ may depend on the choice of $Q$ (see, for example, \cite[Example~3.3]{Marley}), it is natural to seek a uniform upper bound for $r_Q(I)$ in terms of invariants of $I$ alone. In 2000, M.~E.~Rossi \cite[Corollary~1.5]{Rossi} proved that in dimension at most two, the first two Hilbert coefficients and the colength of $I$ give the following uniform bound. Its extension to arbitrary dimension is known as \emph{Rossi's conjecture} (see, for example, \cite[p.~118]{GGHV} and \cite{YS}).

\begin{conj}
The inequality $r_Q(I)\leq e_1(I)-e_0(I)+\ell_A(A/I)+1$ holds for every minimal reduction $Q$ of $I$.
\end{conj}

Rossi's conjecture has been studied extensively and is known to hold, for instance, in each of the following cases. Here we set $\rho:=e_1(I)-e_0(I)+\ell_A(A/I)$ and let $G(I)$ denote the associated graded ring of $I$. 

\begin{enumerate}[\rm(1)]
\item $\rho=0$ (\cite{Huneke,Ooishi}).
\item $\rho=1$ (\cite[Theorem~3.1]{GNO}).
\item $I$ is integrally closed and $\rho= 2$ (\cite[Corollary~4.5]{OR}).
\item $I$ is stretched and $\rho\leq 4$ (\cite[Section~5]{OzekiStretched}).
\item The special fiber ring $A[It]/\m A[It]$ is Cohen--Macaulay (\cite[Corollary~3.5]{CPV}).
\item $\operatorname{depth}G(I)\geq d-2$ (\cite[Theorem~4.3]{RV}).
\item $d\geq 3$, $\operatorname{depth}G(I)\geq d-3$ and $e_3(I)=e_2(I)(e_2(I)-1)$ (\cite[Theorem~4.1]{MS}).
\item $d\geq 3$, $\operatorname{depth}G(I)\geq d-3$, $I$ is integrally closed and $e_3(I)=e_2(I)(e_2(I)-\rho)$ (\cite[Theorem~5.6]{SY}).
\item $d\geq 3$, $e_3(I)=e_2(I)(e_2(I)-1)$ and $e_i(I)=0$ for $4\leq i\leq d$ (\cite[Theorem~1.1(i)]{YS}).
\end{enumerate}

Here, case~(1) follows from independent results of Huneke and Ooishi obtained in 1987, well before Rossi's work. 
Despite these partial results, the conjecture remains open in general. Our first main result settles it in equicharacteristic zero.

\begin{theorem}[{Theorem~\ref{thm:rossi} and Remark~\ref{completion}}]\label{thm:main-rossi}
Suppose that $\operatorname{char}k=0$. 
Then for every minimal reduction $Q$ of $I$ we have
\[
 r_Q(I)\leq e_1(I)-e_0(I)+\ell_A(A/I)+1.
\]
\end{theorem}

A key tool in the proof of Theorem~\ref{thm:main-rossi} is the \emph{Sally module}, introduced by W.~V.~Vasconcelos \cite[Definition~2.1]{V}. The Sally module of $I$ with respect to $Q$ is the graded $A[Qt]$-module
\[
 S=S_Q(I):=I\,A[It]/I\,A[Qt]\cong\bigoplus_{n\geq 1}(I^{n+1}/Q^nI)t^n.
\]

\medskip

Our second objective is to study the structure of Sally modules. One motivation for this study comes from the following equality
\begin{equation}\label{eq:sally-hilbert}
 \ell_A(A/I^{n+1})=e_0(I)\binom{n+d}{d}-\bigl(e_0(I)-\ell_A(A/I)\bigr)\binom{n+d-1}{d-1}-\ell_A(S_n),
\end{equation}
which holds for every $n\geq 0$ (see \cite[Proposition~2.2(2)]{GNO1}). Thus, once $e_0(I)$ and $\ell_A(A/I)$ are fixed, the Hilbert function of $S$ determines that of $I$.

For the remainder of this section, assume that $A$ contains $k$ as a coefficient field, that is, the composite $k\to A\to A/\m$ is an isomorphism. Write $Q=(a_1,\ldots,a_d)$ and let $P=k[X_1,\ldots,X_d]$ be the standard graded polynomial ring. Via the map $P\to A[Qt]$ given by $X_i\mapsto a_it$, we may regard $S$ as a graded $P$-module (see Observation~\ref{P-structure} and Remark~\ref{P-properties}). This leads naturally to the following question.

\begin{quest}\label{question1}
Which graded $P$-modules can be realized as Sally modules?
\end{quest}

Our second main result answers this question up to the addition of a graded free summand:

\begin{theorem}[{Proposition~\ref{pembedding} and Theorem~\ref{thm:cm}}]\label{thm:main-realization}
The following assertions hold.
\begin{enumerate}[\rm(1)]
\item There is an injective graded $P$-homomorphism $S\to P^\rho$, where $\rho=\operatorname{rank}_P S$.
\item Let $0\ne M\subseteq P^s$ be a graded submodule with $M_0=0$, and let $n_1,\ldots,n_b$ be the degrees of a minimal set of homogeneous generators of $M$. Then there exist a $d$-dimensional Cohen--Macaulay local ring $(A,\m,k)$ with coefficient field $k$, an $\m$-primary ideal $I$ of $A$ and a minimal reduction $Q$ of $I$ such that
\[
 S_Q(I)\cong M\oplus\bigoplus_{j=1}^b\bigoplus_{h=1}^{n_j-1}P(-h)^{n_j-h}
\]
as graded $P$-modules.
\end{enumerate}
\end{theorem}

If $M$ is generated in degree one, the free summand in Theorem~\ref{thm:main-realization}(2) vanishes. Together with Theorem~\ref{thm:main-realization}(1), this gives an equivalent condition for a graded $P$-module to be realized as a Sally module $S_Q(I)$ with $r_Q(I)=2$ (Corollary~\ref{cor:red-two}).

\medskip

As an application of Theorem~\ref{thm:main-realization}, we study the possible values of the higher Hilbert coefficients of $I$.

Fix an infinite field $k$. For integers $r\geq 1$ and $d\geq 2$, set
\[
 \mathcal E(r,d):=
 \left\{\,(e_2(I),\ldots,e_d(I))\;\middle|\;
 \begin{array}{@{}l@{}}
 (A,\m,k)\text{ is a Cohen--Macaulay local ring}\\
 \text{of dimension }d\text{ with coefficient field }k,\\
 I\text{ is an }\m\text{-primary ideal of }A,\\
 Q\text{ is a minimal reduction of }I,\\
 \operatorname{rank}_P S_Q(I)=r
 \end{array}
 \right\}.
\]
The equality $|\mathcal E(1,d)|=d$ follows from the results of Goto, Nishida and Ozeki \cite[Theorems~1.2 and~5.1]{GNO} (see also Corollary~\ref{cor:rank-one}). The following theorem shows that the possibilities are far more numerous in higher ranks. Let $p(d)$ denote the number of partitions of $d$.

\begin{theorem}[{Theorem~\ref{sugoigrowth}}]\label{thm:all-coefficient-growth}
For all integers $r,d\geq 2$, we have $|\mathcal E(r,d)|\geq p(d)-1$.
\end{theorem}

By the classical asymptotic formula of Hardy and Ramanujan \cite[formula~(1.41)]{HR}
\[
 p(d)\sim\frac{1}{4d\sqrt{3}}\exp\left(\pi\sqrt{\frac{2d}{3}}\right)
 \qquad(d\to\infty),
\]
the lower bound in Theorem~\ref{thm:all-coefficient-growth} grows faster than any polynomial in $d$.

The rest of this paper is organized as follows. In Section~\ref{sec2}, we establish some basic properties of Sally modules viewed as graded $P$-modules. In particular, we prove Theorem~\ref{thm:main-realization}\textup{(1)}. Section~\ref{sec3} is devoted to the proof of Theorem~\ref{thm:main-rossi}, which settles Rossi's conjecture in equicharacteristic zero. A key ingredient in the proof is an application of the Cayley--Hamilton theorem to graded modules. To make the argument self-contained, we include in Appendix~\ref{app:ch} a proof of the theorem together with the details of its application. In Section~\ref{sec4}, we complete the proof of Theorem~\ref{thm:main-realization} by giving an explicit construction of Sally modules. Finally, in Section~\ref{sec5}, we study the higher Hilbert coefficients of ideals whose Sally modules have fixed rank and prove Theorem~\ref{thm:all-coefficient-growth}.

\begin{ai}
The author established basic properties of Sally modules as graded $P$-modules and gave a preliminary construction for realizing graded $P$-modules as Sally modules.

Subsequent discussions with ChatGPT (GPT-6.3 Astra, OpenAI) led to the following developments. The details of the argument in Appendix~\ref{app:ch} were worked out, and the proof of Rossi's conjecture in equicharacteristic zero (Section~\ref{sec3}) was completed. The preliminary construction was refined into the form presented in Section~\ref{sec4}. As an application of the resulting realization theorem, the lower bound for $|\mathcal E(r,d)|$ in Section~\ref{sec5} was obtained. The model also assisted with the literature search and the drafting and revision of the manuscript. The author independently verified all proofs and citations and takes full responsibility for the manuscript.
\end{ai}

\section{Sally modules over polynomial rings}\label{sec2}

Throughout this paper, we work under the following assumptions.

\begin{setup}\label{setup1}
Let $(A,\m,k)$ be a Cohen--Macaulay local ring of dimension $d\ge1$ with infinite
residue field $k$, and let $I$ be an $\m$-primary ideal of $A$.
Fix a minimal reduction $Q$ of $I$. Since $k$ is infinite, we may write $Q=(a_1,\ldots,a_d)$ (see \cite[Remark~4.6.9 and Corollary~4.6.10]{BH}).
The integer
\[
 r_Q(I):=\min\{n\ge0\mid I^{n+1}=QI^n\}
\]
is called the \emph{reduction number} of $I$ with respect to $Q$.

For an $A$-module $L$, let $\ell_A(L)$ denote its length.
The function $\ell_A(A/I^{n+1})$ agrees with a polynomial in $n$
for all sufficiently large $n$.
We write
\[
 \ell_A(A/I^{n+1})
 =\sum_{i=0}^d(-1)^i e_i(I)\binom{n+d-i}{d-i} \qquad \text{for $n\gg0$}
\]
and call $e_0(I),\ldots,e_d(I)$ the \emph{Hilbert coefficients}
of $I$. 

Let $t$ be an indeterminate over $A$, and let
\[
 \mathcal R:=A[It]
 \qquad\text{and}\qquad
 \mathcal T:=A[Qt]
\]
denote the \emph{Rees algebras} of $I$ and $Q$, respectively.
The \emph{associated graded ring} of $Q$ is
\[
 G(Q):=\mathcal T/Q\mathcal T
       \cong \bigoplus_{n\ge0}Q^n/Q^{n+1}.
\]
It is well-known that $G(Q) \cong (A/Q)[X_1,\ldots,X_d]$ (\cite[Theorem~1.1.8]{BH}). The \emph{Sally module} of $I$ with respect to $Q$ is the
finitely generated graded $\mathcal T$-module
\[
 S=S_Q(I):=I\mathcal R/I\mathcal T
         \cong \bigoplus_{n\ge1}I^{n+1}/Q^nI.
\]
\end{setup}

We first recall the basic properties of Sally modules.

\begin{fact}[{\cite[Lemma~2.1 and Proposition~2.2]{GNO1}}]
\label{fact:sally}
Put $\mathfrak p=\m\mathcal T$. The following assertions hold.
\begin{enumerate}[\rm(1)]
\item $\m^NS=0$ for some $N\ge1$.

\item $\operatorname{Ass}_{\mathcal T}S\subseteq\{\mathfrak p\}$.

\item $\ell_{\mathcal T_{\mathfrak p}}(S_{\mathfrak p})
=e_1(I)-e_0(I)+\ell_A(A/I)$.

\item $S=0$ if and only if $I^2=QI$. If $S\ne0$, then
\[
 \{n\in\mathbb Z\mid [S/\mathcal M S]_n\ne0\}
 =\{1,\ldots,r_Q(I)-1\},
\]
where $\mathcal M=\mathfrak p+\mathcal T_+$ is the graded maximal ideal of $\mathcal T$.
\end{enumerate}
\end{fact}

Let $P=k[X_1,\ldots,X_d]$ be the standard graded polynomial ring, and put $P_+=(X_1,\ldots,X_d)$.
The following observation allows us to study $S$ as a graded $P$-module when $A$ contains a coefficient field.

\begin{observation}\label{P-structure}
Suppose that $A$ contains $k$ as a subfield and that the composite $k\to A\to A/\m=k$ is an isomorphism.
Then $S$ is a finitely generated graded $P$-module via the injective ring homomorphism
\[
 P\longrightarrow\mathcal T,\qquad X_i\longmapsto a_it.
\]
\end{observation}

\begin{proof}
Since the composite
\[
 P\longrightarrow\mathcal T\longrightarrow\mathcal T/\m\mathcal T\cong G(Q)/\m G(Q) \cong P
\]
is an isomorphism, the homomorphism $P\to\mathcal T$ is injective.

By Fact~\ref{fact:sally}\textup{(1)}, we have $\m^NS=0$ for some $N\ge1$. Hence $S$ is finitely generated over $\mathcal T/\m^N\mathcal T$. Consider the composite
\[
 P\longrightarrow (A/\m^N)[X_1,\ldots,X_d]\longrightarrow\mathcal T/\m^N\mathcal T,
\]
where the first map is the natural inclusion and the second map is the surjective graded $(A/\m^N)$-algebra homomorphism given by $X_i\mapsto \overline{a_it}$. Since $A/\m^N$ is finite-dimensional over $k$, the polynomial ring $(A/\m^N)[X_1,\ldots,X_d]$ is finite over $P$. Hence $\mathcal T/\m^N\mathcal T$ is finite over $P$. It follows that $S$ is finitely generated over $P$.
\end{proof}

Throughout the rest of this paper, unless otherwise stated, we assume that $A$ contains $k$ as a coefficient field and regard $S$ as a graded $P$-module via Observation~\ref{P-structure}. 
We now describe the properties of $S$ as a graded $P$-module corresponding to those in Fact~\ref{fact:sally}\textup{(2)--(4)}.

\begin{rem}\label{P-properties}
The following assertions hold.
\begin{enumerate}[\rm(1)]
\item $S$ is $P$-torsionfree.

\item $\operatorname{rank}_P S=e_1(I)-e_0(I)+\ell_A(A/I)$.

\item For every $n\ge1$, $[S/P_+S]_n\cong I^{n+1}/QI^n$ as $k$-vector spaces.

\end{enumerate}
\end{rem}

\begin{proof}
(1): Set $\mathfrak p=\m\mathcal T$. Since the composite $P\to\mathcal T\to\mathcal T/\mathfrak p$ is an isomorphism, we have $P\cap\mathfrak p=(0)$. By Fact~\ref{fact:sally}\textup{(2)}, every zerodivisor on $S$ belongs to $\mathfrak p$. Hence every nonzero element of $P$ is a nonzerodivisor on $S$.

(2): Let $K$ be the field of fractions of $P$ and put $s=\operatorname{rank}_P S$. Choose homogeneous elements $u_1,\ldots,u_s\in S$ whose images form a $K$-basis of $K\otimes_P S$. Put $F:=\sum_{i=1}^s Pu_i (\subseteq S)$. Then $F$ is a $P$-free module of rank $s$. Since $K\otimes_P(S/F)=0$, we have $\dim_P(S/F)\le d-1$. By considering the graded exact sequence $0 \to F \to S \to S/F \to 0$, we get 
\[
 \ell_A(S_n)=\ell_k (S_n)
 =s\binom{n+d-1}{d-1}+\text{(lower-degree terms)}
\]
for all $n\gg0$. Since the left-hand side of \eqref{eq:sally-hilbert} agrees with the Hilbert polynomial of $I$ for $n\gg0$, comparing the coefficients of $\binom{n+d-1}{d-1}$ gives
\[
 -e_1(I)=-\bigl(e_0(I)-\ell_A(A/I)\bigr)-s.
\]
Hence $s=e_1(I)-e_0(I)+\ell_A(A/I)$, as desired.

(3): By the definition of the $P$-module structure on $S$, we get 
\[
 [S/P_+S]_n=[S / (a_1t, \dots, a_dt)S]_{n} \cong (I^{n+1}/Q^nI) / (QI^n/Q^nI) \cong I^{n+1}/QI^n
\]
as $P_0$-modules. Since $P_0=k$, we get the assertion. 
\end{proof}

\begin{defn}
For $h\ge0$, set
\[
E_{[h]} :=\mathcal T+t\mathcal T+\cdots+t^h\mathcal T \subseteq A[t], \qquad L_{[h]}:= E_{[h]}/I\mathcal T.
\]
\end{defn}

\begin{prop}\label{filtration}
The following assertions hold.
\begin{enumerate}[\rm(1)]
\item If $I\ne Q$, then $I\mathcal R\subseteq E_{[r_Q(I)-1]}$ and hence $S\subseteq L_{[r_Q(I)-1]}$.

\item For every $h\ge0$, there is an isomorphism
\[
 L_{[h]}\cong P^{\ell_A(A/I)} \oplus\bigoplus_{j=1}^hP(-j)^{\ell_A(A/Q)}
 \]
as graded $P$-modules.
\end{enumerate}

\end{prop}

\begin{proof}
(1): Put $r=r_Q(I)$. Since $I\ne Q$, we have $r\ge1$. As $I^{n+1}=QI^n$ for every $n\ge r$, $I\mathcal R$ is generated as a $\mathcal T$-module in degrees at most $r-1$. Hence
\[
 I\mathcal R=\sum_{j=0}^{r-1}I^{j+1}t^j\mathcal T
 \subseteq\sum_{j=0}^{r-1}t^j\mathcal T=E_{[r-1]}.
\]
Taking the quotient by $I\mathcal T$, we get $S\subseteq L_{[r-1]}$.

(2): For $h=0$, we have graded $P$-isomorphisms
\[
 L_{[0]}=\mathcal T/I\mathcal T \cong G(Q)/IG(Q) \cong (A/I)[X_1,\ldots,X_d] \cong P^{\ell_A(A/I)}.
\]
Let $h\ge1$. We note that $t^h\mathcal T\cap E_{[h-1]}=Qt^h\mathcal T$ since $[E_{[h-1]}]_{n+h}=Q^{n+1}t^{n+h}= [Qt^h\calT]_{n+h}$ for every $n\ge0$. Hence
\begin{align*}
 L_{[h]}/L_{[h-1]} &\cong E_{[h]}/E_{[h-1]}\cong t^h\mathcal T/(t^h\mathcal T\cap E_{[h-1]})\\
 &= t^h\mathcal T/Qt^h\mathcal T\cong G(Q)(-h)\cong P(-h)^{\ell_A(A/Q)}
\end{align*}
as graded $P$-modules.
Thus the short exact sequence $0\to L_{[h-1]}\to L_{[h]}\to L_{[h]}/L_{[h-1]}\to0$ splits as graded $P$-modules. Hence $L_{[h]}\cong L_{[h-1]}\oplus P(-h)^{\ell_A(A/Q)}$. 
The assertion follows by induction on $h$.
\end{proof}

\begin{lem}\label{sugoi}
Let $R$ be a graded domain, and let $M$ be a graded $R$-module of rank $r>0$.
Let $F$ be a finitely generated graded free $R$-module with a homogeneous basis $\mathbf{e}_1,\ldots,\mathbf{e}_s$.
Suppose that $f:M\to F$ is a graded injective homomorphism.
Then there exists a subset $\{\mathbf{e}_{i_1},\ldots,\mathbf{e}_{i_r}\}\subseteq\{\mathbf{e}_1,\ldots,\mathbf{e}_s\}$
such that the composite
\[
 M\xrightarrow{f}F
 \xrightarrow{\pi}
 \langle\mathbf{e}_{i_1},\ldots,\mathbf{e}_{i_r}\rangle
\]
is injective, where $\pi$ is the projection with respect to the chosen basis.
\end{lem}

\begin{proof}
Let $K$ be the field of fractions of $R$.
Since $M$ embeds in $F$, it is torsionfree.
Choose a basis of $K\otimes_R M$, and let $C$ be the matrix of $K\otimes_R f$ with respect to this basis and $\mathbf{e}_1,\ldots,\mathbf{e}_s$.
Since $C$ has rank $r$, there exist indices $1\le i_1<\cdots<i_r\le s$ such that the submatrix $C'$ consisting of these rows is invertible over $K$.
Let
\[
 \pi:F\longrightarrow
 \langle\mathbf{e}_{i_1},\ldots,\mathbf{e}_{i_r}\rangle
\]
be the projection.
Then $K\otimes_R(\pi\circ f)$ is represented by $C'$ and is therefore bijective.
Since the natural map $M\to K\otimes_R M$ is injective, $\pi\circ f$ is also injective, as the following commutative diagram shows:
\[
\begin{tikzcd}[column sep=8em, row sep=large]
 M \arrow[r, "\pi\circ f"] \arrow[d]
 & \langle\mathbf{e}_{i_1},\ldots,\mathbf{e}_{i_r}\rangle
   \arrow[d] \\
 K\otimes_R M
 \arrow[r, "{K\otimes_R(\pi\circ f)}"']
 & K\otimes_R
   \langle\mathbf{e}_{i_1},\ldots,\mathbf{e}_{i_r}\rangle.
\end{tikzcd}
\]
\end{proof}

\begin{prop}\label{pembedding}
There is an injective graded $P$-homomorphism $S\to P^\rho$, where $\rho=\operatorname{rank}_P S$.
\end{prop}

\begin{proof}
If $S=0$, the assertion is clear. Suppose that $S\ne0$. Then $I\ne Q$ and $\rho>0$ by Remark~\ref{P-properties}(1). By Proposition~\ref{filtration}(1) and (2), we have an injective homomorphism 
\[
 S \longrightarrow L_{[r_Q(I)-1]}\cong P^{\ell_A(A/I)} \oplus\bigoplus_{h=1}^{r_Q(I)-1}P(-h)^{\ell_A(A/Q)}.
\]
Multiplication by $X_1^h$ gives a graded embedding $P(-h)\to P$ for every $h\ge0$. Hence $S$ embeds in $P^s$ for some $s$.
By Lemma \ref{sugoi}, there is a graded injective homomorphism $S\to P^\rho$.
\end{proof}

We will use the following in Section~\ref{sec5}. 

\begin{cor}\label{prop:cokernel}
Suppose that $d\ge2$. Let $ 0\longrightarrow S\longrightarrow P^\rho\longrightarrow C\longrightarrow0$ be a graded exact sequence, where $\rho=\operatorname{rank}_P S$. Then, 
\[
 \ell_k (C_n)=\sum_{j=2}^d(-1)^j e_j(I)\binom{n+d-j}{d-j}
\]
for all $n\gg 0$. 
\end{cor}

\begin{proof}
By \eqref{eq:sally-hilbert} and Remark~\ref{P-properties}\textup{(2)}, we get 
\begin{align*}
 \ell_k (C_n)
 &=\rho\binom{n+d-1}{d-1}-\ell_k(S_n) = (e_1(I)-e_0(I) +\ell_A(A/I))\binom{n+d-1}{d-1} - \ell_A(S_n)\\
 &=\ell_A(A/I^{n+1})-e_0(I)\binom{n+d}{d}+e_1(I)\binom{n+d-1}{d-1}
\end{align*}
for every $n\ge0$. For $n\gg0$, the Hilbert polynomial of $I$ gives the desired equality. 
\end{proof}

\begin{rem}
Suppose that $d\ge2$. Since the leading coefficient of the Hilbert polynomial of $C$ is nonnegative, Corollary~\ref{prop:cokernel} immediately yields Narita's inequality $e_2(I)\ge0$ \cite[Proposition~1 and Theorem~1]{Narita} when $A$ contains a coefficient field.
\end{rem}

\section{Rossi's conjecture}\label{sec3}
In this section, we prove Theorem~\ref{thm:main-rossi}. A key step is to establish the inclusion $a^\rho I^2\subseteq QI^{\rho+1}$ for every $a\in I$, where $\rho=\operatorname{rank}_P S$ (Proposition~\ref{prop:power-inclusion}).
For this purpose, we fix the following notation when $I\ne Q$. 
Let
\[
 \pi:E_{[r_Q(I)-1]}\longrightarrow L_{[r_Q(I)-1]}
 \qquad\text{and}\qquad
 q:S\longrightarrow S/P_+S
\]
be the natural surjections. By Proposition~\ref{filtration}\textup{(1)}, we have $I\mathcal R\subseteq E_{[r_Q(I)-1]}$ and $S\subseteq L_{[r_Q(I)-1]}$. Moreover, since $L_{[r_Q(I)-1]}$ is graded $P$-free by Proposition~\ref{filtration}\textup{(2)}, we can choose a graded $P$-homomorphism
\[
 \sigma:L_{[r_Q(I)-1]}\longrightarrow E_{[r_Q(I)-1]}
\]
such that $\pi\circ\sigma=\operatorname{id}_{L_{[r_Q(I)-1]}}$.

\begin{lem}\label{lift}
Suppose that $I\ne Q$. Then, for every $a\in I$, the following assertions hold.
\begin{enumerate}[{\rm (1)}]
\item The map
\[
 \mu_a:(S/P_+S)(-1)\longrightarrow S/P_+S; \qquad q(\pi(\xi))\longmapsto q(\pi((at)\xi))
\]
where $\xi\in I\mathcal R_+$, is a well-defined graded $P$-homomorphism. 
\item The map
\[
\delta_a:S(-1)\longrightarrow S;\qquad u\longmapsto\pi((at)\sigma(u))
\]
is a well-defined graded $P$-homomorphism.
\item $q\circ \delta_a = \mu_a\circ q(-1)$. 
\end{enumerate}
\end{lem}

\begin{proof}
(1): Since $[S/P_+ S]_0=0$ and $I\calT_+=P_+I\calT\subseteq P_+ I\calR$, we have 
\[
 S/P_+S\cong (I\mathcal R/(P_+I\mathcal R + I\calT))_+ \cong I\mathcal R_+/P_+I\mathcal R.
\]
Since both $I\mathcal R_+$ and $P_+I\mathcal R$ are graded ideals of $\mathcal R$, multiplication by $at\in \calR$ induces the desired graded $P$-homomorphism $\mu_a$.

(2): Let $u\in S_n$ with $n\ge1$. Write $u=\pi(xt^n)$ for some $x\in I^{n+1}$. By the choice of $\sigma$, we have
\[
 \pi(\sigma(u)-xt^n)
 =(\pi\circ\sigma)(u)-\pi(xt^n)
 =u-u=0.
\]
Hence $\sigma(u)-xt^n\in(I\mathcal T)_n=(Q^nI)t^n$, so that $\sigma(u)=(x+v)t^n$ for some $v\in Q^nI$.
Since $Q^nI\subseteq I^{n+1}$, we obtain $(at)\sigma(u)=a(x+v)t^{n+1}\in I^{n+2}t^{n+1} = (I\mathcal R)_{n+1}$ and hence $\pi((at)\sigma(u)) \in S_{n+1}$. Thus $\delta_a$ is a well-defined graded $P$-homomorphism.

(3): Forgetting the gradings, it suffices to show that $q\circ\delta_a=\mu_a\circ q$. Let $u\in S_n$ with $n\ge1$, and write $u=\pi(xt^n)$ for some $x\in I^{n+1}$. By the proof of (2), $\sigma(u)=(x+v)t^n$ for some $v\in Q^nI$. Since $av\in Q^nI^2\subseteq QI^{n+1}$, Remark~\ref{P-properties}(3) gives $q(\pi(avt^{n+1}))=0$ in $(S/P_+ S)_{n+1}$. Hence
\begin{align*}
 (q\circ\delta_a)(u)=q(\pi((at)\sigma(u)))=q(\pi(a(x+v)t^{n+1}))=q(\pi(axt^{n+1}))=\mu_a(q(\pi(xt^n)))=(\mu_a\circ q)(u).
\end{align*}
Thus $q\circ\delta_a=\mu_a\circ q(-1)$ as graded $P$-homomorphisms.
\end{proof}

The maps constructed in Lemma~\ref{lift} allow us to prove the following key proposition.

\begin{prop}\label{prop:power-inclusion}
Let $\rho=\operatorname{rank}_P S$. For every $a\in I$, we have $a^\rho I^2\subseteq QI^{\rho+1}$.
\end{prop}
\begin{proof}
If $\rho=0$, then $S=0$ since $S$ is torsionfree over $P$. Hence $I^2=QI$ by Fact~\ref{fact:sally}(4). Suppose that $\rho>0$, and let $a\in I$. Since $S$ is a finitely generated graded torsionfree $P$-module of rank $\rho$ and $\delta_a:S(-1)\to S$ is a graded $P$-homomorphism, Theorem~\ref{CH} gives
\[
 \operatorname{Im}(\delta_a^\rho)\subseteq P_+S.
\]
By Lemma~\ref{lift}\textup{(3)}, it follows that $\mu_a^\rho\circ q=q\circ\delta_a^\rho=0$. 
As $q$ is surjective, we obtain $\mu_a^\rho=0$. Thus, for every $x\in I^2$, we have
\[
 0=\mu_a^\rho(q(\pi(xt)))=q(\pi(a^\rho xt^{\rho+1})).
\]
Since $(S/P_+ S)_{\rho+1}\cong I^{\rho+2}t^{\rho+1}/(QI^{\rho+1})t^{\rho+1}$ by Remark~\ref{P-properties}\textup{(3)}, we get $a^\rho x\in QI^{\rho+1}$. Hence $a^\rho I^2\subseteq QI^{\rho+1}$.
\end{proof}
We recall the following polarization identity (see, for example, \cite[formula~(7)]{Thomas}). We include a proof for the reader's convenience.
\begin{lem}\label{lem:polarization}
For every integer $r\ge1$, the following identity holds in $\mathbb Z[X_1,\ldots,X_r]$:
\[
 r!X_1\cdots X_r=\sum_{J\subseteq\{1,\ldots,r\}}(-1)^{r-|J|}\Big(\sum_{j\in J}X_j\Big)^r.
\]
\end{lem}
\begin{proof}
Let $F$ denote the polynomial on the right-hand side. Fix $1\le i\le r$. When we substitute $0$ for $X_i$ in $F$, the terms indexed by $J$ and $J\cup\{i\}$ cancel for every $J\subseteq\{1,\ldots,r\}\setminus\{i\}$. Hence
\[
 F(X_1,\ldots,X_{i-1},0,X_{i+1},\ldots,X_r)=0,
\]
so that $X_i$ divides $F$. Since this holds for every $i$, the product $X_1\cdots X_r$ divides $F$. As $F$ is homogeneous of degree $r$, we have $F=cX_1\cdots X_r$ for some $c\in\mathbb Z$.
Only the term indexed by $J=\{1,\ldots,r\}$ contributes to the coefficient of $X_1\cdots X_r$ in $F$. Thus $c$ is the coefficient of $X_1\cdots X_r$ in $(X_1+\cdots+X_r)^r$, which is $r!$.
\end{proof}
\begin{thm}\label{thm:rossi}
Let $\rho=\operatorname{rank}_P S$. If $\operatorname{char}k=0$ or $\operatorname{char}k=p>\rho$, then
\[
 r_Q(I)\le e_1(I)-e_0(I)+\ell_A(A/I)+1.
\]
\end{thm}
\begin{proof}
By Remark~\ref{P-properties}\textup{(2)}, we have $\rho=e_1(I)-e_0(I)+\ell_A(A/I)$. Thus it suffices to show that $r_Q(I)\le \rho+1$. If $\rho=0$, then $I^2=QI$, so we may assume that $\rho\ge1$.
Let $x_1,\ldots,x_\rho\in I$. By Lemma~\ref{lem:polarization}, we have
\[
 \rho!x_1\cdots x_\rho=\sum_{J\subseteq\{1,\ldots,\rho\}}(-1)^{\rho-|J|}\left(\sum_{j\in J}x_j\right)^\rho.
\]
For each $J\subseteq\{1,\ldots,\rho\}$, the sum $\sum_{j\in J}x_j$ belongs to $I$. Hence Proposition~\ref{prop:power-inclusion} gives
\[
 \left(\sum_{j\in J}x_j\right)^\rho I^2\subseteq QI^{\rho+1}.
\]
It follows that $\rho!x_1\cdots x_\rho I^2\subseteq QI^{\rho+1}$. Since $x_1,\ldots,x_\rho$ are arbitrary, we obtain $\rho!I^{\rho+2}\subseteq QI^{\rho+1}$. 
Under either assumption on $\operatorname{char}k$, each of $1,\ldots,\rho$ is nonzero in $k$. Thus $0 \ne \rho!\in k\subseteq A$ is a unit of $A$, and we get $I^{\rho+2}=QI^{\rho+1}$. Therefore $r_Q(I)\le \rho+1$.
\end{proof}

We now deduce Theorem~\ref{thm:main-rossi} from Theorem~\ref{thm:rossi}.

\begin{rem}\label{completion}
In this remark, we do not assume that $A$ contains a coefficient field.
In addition to the assumptions in Setup~\ref{setup1}, suppose that $\operatorname{char}k=0$.

Let $\widehat A$ denote the $\m$-adic completion of $A$. Then $\widehat A$ is a Cohen--Macaulay local ring of dimension $d$. Since $\widehat A$ is equicharacteristic, it contains a coefficient field by Cohen's structure theorem (\cite[Theorem~28.3(ii)]{Matsumura}). 

Hence, by Theorem~\ref{thm:rossi}, we get
\[
 r_{Q\widehat A}(I\widehat A)\le e_1(I\widehat A)-e_0(I\widehat A)+\ell_{\widehat A}(\widehat A/I\widehat A)+1.
\]
On the other hand, since $\widehat A$ is faithfully flat over $A$ and $A/\m\cong\widehat A/\m\widehat A$, we have $r_Q(I)=r_{Q\widehat A}(I\widehat A)$, $e_i(I)=e_i(I\widehat A)$, and $\ell_A(A/I)=\ell_{\widehat A}(\widehat A/I\widehat A)$. Thus, we get $r_Q(I)\le e_1(I)-e_0(I)+\ell_A(A/I)+1$, as desired.
\end{rem}

%
%
%

\section{Which graded modules can be realized as Sally modules?}\label{sec4}

Proposition~\ref{pembedding} asserts that every Sally module $S$ admits an injective graded $P$-homomorphism $S\to P^\rho$, where $\rho=\operatorname{rank}_P S$. We now consider the converse problem. Since $S_0=0$, we consider nonzero graded submodules $M\subseteq P^s$ with $M_0=0$. Theorem~\ref{thm:cm} shows that every such $M$ occurs as a direct summand of a Sally module with a graded $P$-free complement.

\begin{theorem}\label{thm:cm}
Let $0\ne M\subseteq P^s$ be a graded submodule with $M_0=0$,
and let $n_1,\ldots,n_b$ be the degrees of
minimal homogeneous generators of $M$.
Then there exist a Cohen--Macaulay local ring $(A,\m,k)$
of dimension $d$ containing $k$, with $k\to A/\m$ an isomorphism,
an $\m$-primary ideal $I$, and a minimal reduction $Q$ of $I$
such that
\[
 S_Q(I)\cong M\oplus \bigoplus_{j=1}^b \bigoplus_{h=1}^{n_j-1}P(-h)^{n_j-h}
\]
as graded $P$-modules.
\end{theorem}

\begin{proof}
Let $\mathbf f_1,\ldots,\mathbf f_b$ be minimal homogeneous generators of $M(\subseteq P^s)$
with $\deg \mathbf f_j=n_j$, and write
\[
 \mathbf f_j=(f_{1j},\ldots,f_{sj})\in M
\]
for $1\le j\le b$, where $f_{\alpha j}\in P_{n_j}$ for all $\alpha,j$. Since $M_0=0$, we have $n_j\ge1$ for every $j$.
Let
\[
 \underline{x}=(x_1,\ldots,x_d),\qquad
 \underline{y}=(y_1,\ldots,y_s),\qquad
 \underline{z}=(z_1,\ldots,z_b)
\]
be lists of indeterminates over $k$.
Set
\[
 A=k[[\underline{x},\underline{y},\underline{z}]]/\fka,
\]
where $\fka$ is the ideal of
$k[[\underline{x},\underline{y},\underline{z}]]$ defined by
\[
\begin{aligned}
 \fka={}&
 (\underline{y})^2+(\underline{y})(\underline{z})+(z_i z_j\mid 1\le i<j\le b)
 +\left(
 z_j^{n_j+1}
 -\sum_{\alpha=1}^s f_{\alpha j}(\underline{x})y_\alpha
 \;\middle|\;1\le j\le b
 \right).
\end{aligned}
\]

Note that
\begin{equation}\label{eq:z-nilpotent}
 z_j^{n_j+2}=z_j\sum_{\alpha=1}^s f_{\alpha j}(\underline{x})y_\alpha= \sum_{\alpha=1}^s f_{\alpha j}(\underline{x})(y_\alpha z_j) =0
 \qquad \text{for $1\le j\le b$}
\end{equation}
in $A$. Set
\[
 \m=(\underline{x},\underline{y},\underline{z})A,\qquad
 Q=(\underline{x})A,\qquad I=Q+(\underline{z})A.
\]
We first establish the following claim.

\begin{claim}\label{claim1}
\begin{enumerate}[\rm(1)]
\item $A$ is a Cohen--Macaulay local ring of dimension $d$.
\item $I$ is $\m$-primary, and $Q$ is a minimal reduction of $I$.
\end{enumerate}
\end{claim}

\begin{proof}[Proof of Claim~\ref{claim1}]
(1): Set $B:=k[[\underline{x},\underline{y},\underline{z}]]/\mathfrak b$, where
\[
 \mathfrak b:=(\underline{y})^2+(\underline{y})(\underline{z})
 +(z_i z_j\mid 1\le i<j\le b)
 +(z_j^{n_j+2}\mid 1\le j\le b).
\]
By \eqref{eq:z-nilpotent}, we have $\mathfrak b\subseteq\mathfrak a$. Clearly, $B$ is a free $k[[\underline{x}]]$-module with basis
\[
 1,\qquad y_1,\ldots,y_s,\qquad z_j^p\quad(1\le j\le b,\ 1\le p\le n_j+1).
\]
Replacing each $z_j^{n_j+1}$ in the above basis by $z_j^{n_j+1}-\sum_{\alpha=1}^s f_{\alpha j}(\underline{x})y_\alpha$ gives another $k[[\underline{x}]]$-basis of $B$. Since these $b$ new basis elements generate $\mathfrak a/\mathfrak b$ as an ideal of $B$ and are annihilated by $(\underline{y},\underline{z})$, they form a $k[[\underline{x}]]$-basis of $\mathfrak a/\mathfrak b$. Hence $A\cong B/(\mathfrak a/\mathfrak b)$ is a free $k[[\underline{x}]]$-module with basis
\begin{equation}\label{eq:cm-basis}
 1,\qquad y_1,\ldots,y_s,\qquad z_j^p\quad(1\le j\le b,\ 1\le p\le n_j).
\end{equation}
Thus $x_1,\ldots,x_d$ form an $A$-regular sequence and a system of parameters of $A$. Hence $A$ is a Cohen--Macaulay local ring of dimension $d$.

(2): As shown in (1), $Q$ is a parameter ideal of $A$; hence $I$ is $\m$-primary. Moreover, $(\underline{z})A$ is nilpotent by \eqref{eq:z-nilpotent} and the defining relations of $A$. Hence
\[
 I^{n+1}=(Q+(\underline{z})A)^{n+1} = QI^n+(\underline{z})^{n+1}A=QI^n\qquad \text{for $n\gg0$}.
\]
Thus $Q$ is a minimal reduction of $I$.
\end{proof}

We resume the proof of Theorem~\ref{thm:cm}. Put $S=S_Q(I)$. Recall that each $f(\underline{X})\in P_n$ acts on $I\mathcal R$ by multiplication by $f(\underline{x})t^n$ (see Observation~\ref{P-structure}). Define a graded $P$-homomorphism 
$\displaystyle \psi\colon M\oplus~\bigoplus_{j=1}^b\bigoplus_{h=1}^{n_j-1}P(-h)^{n_j-h}
 \longrightarrow I\mathcal R$ by
\[
 \psi(\mathbf g)=\sum_{\alpha=1}^s g_\alpha(\underline{x})y_\alpha t^n,
 \qquad
 \psi(\mathbf e_{j,h,p})=z_j^pt^h,
\]
where $\mathbf g=(g_1,\ldots,g_s)\in M_n$ and, for each $j,h$, the vectors $\mathbf e_{j,h,p}$ with $h+1\le p\le n_j$ form the standard basis of $P(-h)^{n_j-h}$. 
Note that $\psi$ is well-defined. Indeed, writing $\mathbf g=\sum_{n_j\le n}w_j\mathbf f_j$ with $w_j\in P_{n-n_j}$, we have
\begin{align*}
 \psi(\mathbf g) =&\sum_{\alpha=1}^s g_\alpha(\underline{x})y_\alpha t^n=\sum_{\alpha=1}^s\left(\sum_{n_j\le n}w_j(\underline{x})f_{\alpha j}(\underline{x})\right)y_\alpha t^n\\
 =&\sum_{n_j\le n}w_j(\underline{x})\left(\sum_{\alpha=1}^s f_{\alpha j}(\underline{x})y_\alpha\right)t^n
 =\sum_{n_j\le n}w_j(\underline{x})z_j^{n_j+1}t^n \in I^{n+1}t^n=(I\mathcal R)_n,
\end{align*}
where the fourth equality follows from the defining relations of $A$ and the inclusion follows from $w_j(\underline{x})\in Q^{n-n_j}$ and $z_j^{n_j+1}\in I^{n_j+1}$. Also, $\psi(\mathbf e_{j,h,p})=z_j^pt^h\in(I\mathcal R)_h$ since $h+1\le p$.

Let $\pi\colon I\mathcal R\to S$ and $q\colon S\to S/P_+S$ be the natural surjections and put $\Psi:=\pi\circ\psi$. To complete the proof, we show that $\Psi$ is bijective.

\medskip
(surjectivity of $\Psi$): By the graded Nakayama lemma, it suffices to show that $(q\circ\Psi)_h$ is surjective for every $h\ge1$. 
By the defining relations of $A$ and \eqref{eq:z-nilpotent}, we have
\begin{align*}
 I^{h+1}=QI^h+(z_1,\ldots,z_b)^{h+1} A= QI^h+(z_1^{h+1},\ldots,z_b^{h+1})A = QI^h+\sum_{j=1}^b\sum_{p=h+1}^{n_j+1}kz_j^p.
\end{align*}
Since $\pi(QI^ht^h)=\pi\bigl(P_1(I\mathcal R)_{h-1}\bigr)=P_1S_{h-1}\subseteq P_+S$, 
we obtain
\begin{align*}
 [S/P_+S]_h
 &=q(\pi(I^{h+1}t^h))=\sum_{j=1}^b\sum_{p=h+1}^{n_j+1}kq(\pi(z_j^pt^h)).
\end{align*}
Here, for $1\le j\le b$ and $h+1\le p\le n_j+1$, we have
\[
 q(\pi(z_j^pt^h))=
 \begin{cases}
 (q\circ\Psi)(\mathbf e_{j,h,p}) & (p\le n_j),\\
 (q\circ\Psi)(\mathbf f_j) & (p=n_j+1,\ h=n_j),\\
 0 & (p=n_j+1,\ h<n_j).
 \end{cases}
\]
Indeed, the first two equalities follow from the definition of $\Psi$ and the defining relations of $A$. For the last equality, if $h<n_j$, then
\[
 z_j^{n_j+1}=\sum_{\alpha=1}^s f_{\alpha j}(\underline{x})y_\alpha
 \in Q^{n_j}\subseteq Q^{h+1}\subseteq QI^h,
\]
so that $\pi(z_j^{n_j+1}t^h)\in P_+S$. 
Thus $(q\circ\Psi)_h$ is surjective. 

\medskip
(injectivity of $\Psi$): Let $\mathbf g+\sum_{j,h,p}u_{j,h,p}\mathbf e_{j,h,p}\in\Ker\Psi$ be a homogeneous element of degree $n$, where $\mathbf g\in M_n$ and $u_{j,h,p}\in P_{n-h}$. By the definition of $\Psi$, we have
\begin{align}\label{eq:psi-image}
\begin{aligned}
 \psi\left(\mathbf g+\sum_{j,h,p}u_{j,h,p}\mathbf e_{j,h,p}\right)
 &=\sum_{\alpha=1}^s g_\alpha(\underline{x})y_\alpha t^n
 +\sum_{j=1}^b\sum_{h=1}^{n_j-1}\sum_{p=h+1}^{n_j}
 u_{j,h,p}(\underline{x})z_j^pt^n\\
 &=\sum_{\alpha=1}^s g_\alpha(\underline{x})y_\alpha t^n
 +\sum_{j=1}^b\sum_{p=2}^{n_j}\sum_{h=1}^{p-1}
 u_{j,h,p}(\underline{x})z_j^pt^n\\
 &=\left\{
 \sum_{\alpha=1}^s g_\alpha(\underline{x})y_\alpha
 +\sum_{j=1}^b\sum_{p=2}^{n_j}
 \left(\sum_{h=1}^{p-1}u_{j,h,p}(\underline{x})\right)z_j^p
 \right\}t^n
 \in(I\mathcal T)_n=Q^nIt^n.
\end{aligned}
\end{align}
On the other hand, by \eqref{eq:cm-basis} and the defining relations of $A$, we have
\begin{align*}
 Q^nI
 &=(\underline{x})^{n+1}A+(\underline{x})^n(\underline{z})A\\
 &=(\underline{x})^{n+1}\cdot1
 \oplus\bigoplus_{\alpha=1}^s(\underline{x})^{n+1}y_\alpha
 \oplus\bigoplus_{j=1}^b\bigoplus_{p=1}^{n_j}(\underline{x})^nz_j^p
\end{align*}
as $k[[\underline{x}]]$-modules. Here, the direct sum decomposition is obtained by restricting the coefficients of the basis elements in \eqref{eq:cm-basis}. Comparing the coefficients of the basis elements in \eqref{eq:psi-image} with the above decomposition of $Q^nI$, we obtain
\[
 g_\alpha(\underline{x})\in(\underline{x})^{n+1},
 \qquad
 \sum_{h=1}^{p-1}u_{j,h,p}(\underline{x})\in(\underline{x})^n
\]
for all $\alpha,j,p$. Since $g_\alpha$ is homogeneous of degree $n$, we have $g_\alpha=0$. Moreover, the nonzero terms in the second sum are homogeneous of distinct degrees $n-h<n$. Hence every $u_{j,h,p}$ is zero. Thus $\Psi$ is injective. 
This completes the proof of Theorem~\ref{thm:cm}.
\end{proof}

\begin{cor}\label{cor:red-two}
Let $M$ be a finitely generated graded $P$-module of rank $r>0$. The following conditions are equivalent.
\begin{enumerate}[\rm(1)]
\item $M\cong S_Q(I)$ as graded $P$-modules for some $d$-dimensional Cohen--Macaulay local ring $(A,\m,k)$ with coefficient field $k$, an $\m$-primary ideal $I$ of $A$ and a minimal reduction $Q$ of $I$ satisfying $r_Q(I)=2$.

\item $M$ is generated in degree one and admits an injective graded $P$-homomorphism $M\to P^r$.
\end{enumerate}
\end{cor}

\begin{proof}
(1) $\Rightarrow$ (2): Set $S=S_Q(I)$. Since $r_Q(I)=2$, $[S/P_+S]_n=0$ for all $n\geq 2$ by Remark~\ref{P-properties}\textup{(3)}. It follows that $S=PS_1$. The desired injection is given by Proposition~\ref{pembedding}.

(2) $\Rightarrow$ (1): Apply Theorem~\ref{thm:cm} to the image of $M$ in $P^r$. Since $M$ is generated in degree one, the free summand in that theorem vanishes, and hence $S_Q(I)\cong M$ as graded $P$-modules. Since $M=PM_1\ne0$, Remark~\ref{P-properties}\textup{(3)} gives $I^2\ne QI$ and $I^3=QI^2$. Thus $r_Q(I)=2$.
\end{proof}

\section{An abundance of Hilbert polynomials}\label{sec5}

In this section, we apply the results of Section~\ref{sec4} to study the possible tuples of higher Hilbert coefficients. Our main interest is in how the number of such tuples grows with the dimension $d$.

We work in Setup~\ref{setup1} with a fixed coefficient field $k$ and assume that $d\ge2$. Recall that, for each integer $r\ge1$, we set
\[
 \mathcal E(r,d):=
 \left\{\,(e_2(I),\ldots,e_d(I))\;\middle|\;
 \begin{array}{@{}l@{}}
 (A,\m,k)\text{ is a Cohen--Macaulay local ring}\\
 \text{of dimension }d\text{ with coefficient field }k,\\
 I\text{ is an }\m\text{-primary ideal of }A,\\
 Q\text{ is a minimal reduction of }I,\\
 \operatorname{rank}_P S_Q(I)=r
 \end{array}
 \right\}.
\]

We first recover the description of Sally modules of rank one due to Goto, Nishida and Ozeki.

\begin{cor}[{\cite[Theorems~1.2 and~5.1]{GNO}}]\label{cor:rank-one}
If $\operatorname{rank}_P S=1$, then, after a linear change of variables, $S\cong(X_1,\ldots,X_c)P$ as graded $P$-modules for some $1\le c\le d$. Conversely, every such ideal occurs as a Sally module. In particular, $|\mathcal E(1,d)|=d$.
\end{cor}

\begin{proof}
Since $\operatorname{rank}_P S=1$, Proposition~\ref{prop:power-inclusion} gives $I^3=QI^2$. As $S\ne0$, we have $r_Q(I)=2$. Hence, by Corollary~\ref{cor:red-two}, we may identify $S$ with a graded ideal of $P$ generated in degree one. Extending a $k$-basis of $S_1$ to one of $P_1$ gives the desired change of variables. The converse also follows from Corollary~\ref{cor:red-two}.

Since the quotients $P/(X_1,\ldots,X_c)P$ for $1\le c\le d$ have pairwise distinct Hilbert polynomials, Corollary~\ref{prop:cokernel} gives $|\mathcal E(1,d)|=d$.
\end{proof}

We now turn to the case of higher ranks. Let $p(d)$ denote the number of partitions of $d$, that is, the number of sequences of integers $d_1\geq\cdots\geq d_s\geq1$ such that $d_1+\cdots+d_s=d$.

\begin{theorem}\label{sugoigrowth}
For all integers $r,d\geq 2$, we have $|\mathcal E(r,d)|\geq p(d)-1$.
\end{theorem}

\begin{proof}

We first consider the case $r=2$. Let $d_1\geq\cdots\geq d_s\geq1$ be integers such that $s\geq2$ and $d_1+\cdots+d_s=d$. Since $s=1$ forces $d_1=d$, the number of such sequences is $p(d)-1$. Write
\[
 \{X_1,\ldots,X_d\}=B_1\sqcup\cdots\sqcup B_s
\]
with $|B_i|=d_i$, and put $J_i=(X\mid X\in B_i)$ for each $1\leq i\leq s$.

Let $\mathbf e_1,\mathbf e_2$ be the standard basis of $P^2$. Since $k$ is infinite, we may choose pairwise distinct elements $\alpha_1,\ldots,\alpha_s\in k$. Put
\[
 M:=\sum_{i=1}^s J_i(\mathbf e_1+\alpha_i\mathbf e_2)\subseteq P^2 \qquad \text{and} 
 \qquad C:=P^2/M.
\]
The module $M$ is generated in degree one and $\operatorname{rank}_P M=2$. Indeed, letting $K$ denote the fraction field of $P$, we have $K\otimes_P M=\sum_{i=1}^s K(\mathbf e_1+\alpha_i\mathbf e_2)=K^2$ since $s\geq2$. Hence Corollary~\ref{cor:red-two} gives a Sally module $S_Q(I)\cong M$.

Let $\overline{\mathbf e}_1,\overline{\mathbf e}_2$ denote the images of $\mathbf e_1,\mathbf e_2$ in $C$, respectively. By the definition of $M$, for each $1\leq i\leq s$, we have
\begin{align}\label{eq521}
 X\overline{\mathbf e}_1=-\alpha_iX\overline{\mathbf e}_2,
\end{align}
where $X\in B_i$. Thus $C_1=P_1\overline{\mathbf e}_1+P_1\overline{\mathbf e}_2=P_1\overline{\mathbf e}_2$ and hence $C_n=P_{n-1}C_1=P_n\overline{\mathbf e}_2$ for every $n\geq1$.

Moreover, let $i\ne j$ and take $X\in B_i$ and $Y\in B_j$. By \eqref{eq521}, we have $-\alpha_iXY\overline{\mathbf e}_2 =XY\overline{\mathbf e}_1 =-\alpha_jXY\overline{\mathbf e}_2$.
Since $\alpha_i\ne\alpha_j$, it follows that $XY\overline{\mathbf e}_2=0$. Hence
\[
 C_n=P_n\overline{\mathbf e}_2 = \sum_{i=1}^s k[B_i]_n\overline{\mathbf e}_2,
\]
where $k[B_i]$ denotes the polynomial ring over $k$ in the variables belonging to $B_i$.

We now show that $C_n\cong\bigoplus_{i=1}^s k[B_i]_n$ as $k$-vector spaces. Let $f_i\in k[B_i]_n$ for $1\leq i\leq s$ and suppose that $\left(\sum_{i=1}^s f_i\right)\mathbf e_2\in M=\sum_{i=1}^s J_i(\mathbf e_1+\alpha_i\mathbf e_2)$. For each $i$, substituting $0$ for all the variables outside $B_i$ gives
\[
 f_i\mathbf e_2\in k[B_i](\mathbf e_1+\alpha_i\mathbf e_2).
\]
Hence $f_i=0$ for every $i$, showing that the natural surjection $\bigoplus_{i=1}^s k[B_i]_n\to C_n$ is injective.
Consequently,
\[
 \ell_k(C_n) = \ell_k\left(\bigoplus_{i=1}^s k[B_i]_n\right) 
 =\sum_{i=1}^s\ell_k(k[B_i]_n)
 =\sum_{i=1}^s\binom{n+d_i-1}{d_i-1}.
\]
On the other hand, by Corollary~\ref{prop:cokernel}, we have
\[
 \ell_k(C_n)=\sum_{j=2}^d(-1)^j e_j(I)\binom{n+d-j}{d-j}
\]
for all $n\gg0$. Hence
\[
 |\{i\mid d_i=d-j+1\}|=(-1)^j e_j(I) \qquad \text{for all $2\leq j\leq d$. }
\]
Since $d-1\geq d_1\geq\cdots\geq d_s\geq1$, the tuple $(e_2(I),\ldots,e_d(I))$ uniquely determines the sequence $d_1,\ldots,d_s$. Thus $|\mathcal E(2,d)|\geq p(d)-1$.

For $r>2$, the graded submodule $M\oplus P_+^{\oplus(r-2)}\subseteq P^r$ has rank $r$ and is generated in degree one, so it can be realized as a Sally module by Corollary~\ref{cor:red-two}. Moreover,
\[
 P^r/(M\oplus P_+^{\oplus(r-2)})
 \cong C\oplus k^{r-2}
\]
has the same Hilbert polynomial as $C$. Thus, by Corollary~\ref{prop:cokernel}, the same tuple of higher Hilbert coefficients occurs in rank $r$, proving the desired inequality.
\end{proof}

%
%


\appendix
\section{Cayley--Hamilton theorem}\label{app:ch}

In this appendix, we give a self-contained proof of Theorem~\ref{CH}, which plays a key role in the proof of Rossi's conjecture in Section~\ref{sec3}.

Let $R$ be a commutative ring, and let $A\in\operatorname{Mat}_r(R)$ with $r\ge1$. Recall that the \emph{characteristic polynomial} of $A$ is
\[
 \Phi_A(\lambda):=\det(\lambda E_r-A)=\lambda^r+c_1\lambda^{r-1}+\cdots+c_r\in R[\lambda],
\]
where $E_r$ denotes the identity matrix of size $r$ and $R[\lambda]$ is the polynomial ring over $R$ with $\deg\lambda=1$.
The Cayley--Hamilton theorem holds over arbitrary commutative rings as follows:

\begin{lem}[Cayley--Hamilton]\label{CHlem}
$\Phi_A(A):=A^r+c_1A^{r-1}+\cdots+c_rE_r=O$.
\end{lem}

\begin{proof}
Let $B(\lambda)$ be the adjugate of $\lambda E_r-A$. Since each entry of $B(\lambda)$ has degree at most $r-1$ in $\lambda$, we may write
\[
 B(\lambda)=B_0\lambda^{r-1}+B_1\lambda^{r-2}+\cdots+B_{r-1}
\]
with $B_i\in\operatorname{Mat}_r(R)$ for $0\le i\le r-1$. By the adjugate identity, we have
{\small
\[
(\lambda E_r-A)(B_0\lambda^{r-1}+B_1\lambda^{r-2}+\cdots+B_{r-1}) =(\lambda E_r-A) B(\lambda)=\det(\lambda E_r-A) E_r = \lambda^rE_r+c_1\lambda^{r-1}E_r+\cdots+c_rE_r.
\]
}
Comparing coefficients of $\lambda$ gives
\[
 B_0=E_r, \qquad  B_i-AB_{i-1}=c_iE_r \quad (1\le i\le r-1),\qquad \text{and} \quad  -AB_{r-1}=c_rE_r.
\]
Multiplying the first equality on the left by $A^r$ gives $A^r=A^rB_0$. Similarly, for $1\le i\le r-1$, multiplying $B_i-AB_{i-1}=c_iE_r$ on the left by $A^{r-i}$ gives $c_iA^{r-i}=A^{r-i}B_i-A^{r-i+1}B_{i-1}$. Hence
\begin{align*}
 \Phi_A(A)
 &=A^r+c_1A^{r-1}+\cdots+c_rE_r\\
 &=A^rB_0+\sum_{i=1}^{r-1}\bigl(A^{r-i}B_i-A^{r-i+1}B_{i-1}\bigr)-AB_{r-1}=O.
\end{align*}
\end{proof}

\begin{rem}
Let $F$ be a free $R$-module of rank $r$, and let $f:F\to F$ be an $R$-endomorphism. Then the characteristic polynomial of a matrix representing $f$ is independent of the choice of basis. Indeed, if $A$ and $A'$ represent $f$ with respect to two bases of $F$, then $A'=U^{-1}AU$ for some $U\in\operatorname{GL}_r(R)$. Hence
\[
 \Phi_{A'}(\lambda)=\det(\lambda E_r-U^{-1}AU)=\det\bigl(U^{-1}(\lambda E_r-A)U\bigr)=\Phi_A(\lambda).
\]
We denote this polynomial by $\Phi_f(\lambda)$.
\end{rem}

\begin{lem}\label{lem:graded-free-charpoly}
Let $R$ be a graded commutative ring, let $F$ be a graded free $R$-module of rank $m$, and let $f:F(-1)\to F$ be a graded $R$-homomorphism. 
Then $\Phi_f(\lambda)$ is homogeneous of degree $m$. 
\end{lem}

\begin{proof}
Choose a homogeneous basis $\mathbf e_1,\ldots,\mathbf e_m$ of $F$ and put $b_i=\deg\mathbf e_i$. Let $A=(a_{ij})$ be the matrix of $f$ with respect to this basis, so that $f(\mathbf e_j)=\sum_{i=1}^m a_{ij}\mathbf e_i$.
Since $\mathbf e_j$ has degree $b_j+1$ in $F(-1)$, we have $f(\mathbf e_j)\in F_{b_j+1}$ and hence $a_{ij}\in R_{1+b_j-b_i}$. Write $\lambda E_m-A=(h_{ij})$. Since $\deg\lambda=1$ and $\lambda$ occurs only on the diagonal, we also have $h_{ij}\in R[\lambda]_{1+b_j-b_i}$. Expanding the determinant of $(h_{ij})$ gives
\[
 \Phi_f(\lambda)=\sum_{\sigma\in\mathfrak S_m}\operatorname{sgn}(\sigma)\prod_{i=1}^m h_{i,\sigma(i)}.
\]
For each $\sigma\in\mathfrak S_m$, the product $\prod_{i=1}^m h_{i,\sigma(i)}$ is homogeneous of degree $\sum_{i=1}^m(1+b_{\sigma(i)}-b_i)=m$. Thus $\Phi_f(\lambda)$ is homogeneous of degree $m$.
\end{proof}

\begin{lem}\label{lem:monic-factors}
Let $R$ be an integrally closed domain with fraction field $K$, and let $f,g\in K[\lambda]$ be monic polynomials. If $fg\in R[\lambda]$, then $f,g\in R[\lambda]$.
\end{lem}

\begin{proof}
Let $\overline K$ be an algebraic closure of $K$. In $\overline K[\lambda]$, write
\[
 f(\lambda)=\prod_{i=1}^m(\lambda-\alpha_i),\qquad g(\lambda)=\prod_{j=1}^n(\lambda-\beta_j).
\]
Since $\alpha_i$ and $\beta_j$ are roots of the monic polynomial $fg\in R[\lambda]$, they are integral over $R$. Hence so are all the coefficients of $f$ and $g$. 
Since these coefficients belong to $K$ and $R$ is integrally closed, they belong to $R$.
\end{proof}

\begin{prop}\label{prop:graded-charpoly}
Let $R=\bigoplus_{n\ge0}R_n$ be a graded integrally closed domain with fraction field $K$. Let $M$ be a finitely generated graded $R$-module of rank $r>0$, and let $\delta:M(-1)\to M$ be a graded $R$-homomorphism. Then $\Phi_{K\otimes_R\delta}(\lambda)\in R[\lambda]$, and it is homogeneous of degree $r$.
\end{prop}

\begin{proof}
Choose homogeneous generators $v_1,\ldots,v_m$ of $M$ and put $b_j=\deg v_j$. Set $F=\bigoplus_{j=1}^m R(-b_j)$, and let $\varepsilon:F\to M$ be the graded surjection sending the $j$th standard basis vector $\mathbf e_j$ to $v_j$. Since $F(-1)$ is graded free, there exists a graded $R$-homomorphism $\widetilde\delta:F(-1)\to F$ that makes the following diagram commute.
\[
\begin{tikzcd}[column sep=large, row sep=large]
 F(-1) \arrow[r, "\varepsilon(-1)"] \arrow[d, "\widetilde\delta"'] & M(-1) \arrow[d, "\delta"]\\
 F \arrow[r, "\varepsilon"'] & M
\end{tikzcd}
\]
Forgetting the grading and applying $K\otimes_R-$ to the above diagram, we obtain a commutative diagram of $K$-vector spaces.
With respect to the basis $1\otimes\mathbf e_1,\ldots,1\otimes\mathbf e_m$, the matrix of $K\otimes_R\widetilde\delta$ is the same as that of $\widetilde\delta$ over $R$. Hence
\[
 \Phi_{K\otimes_R\widetilde\delta}(\lambda)=\Phi_{\widetilde\delta}(\lambda)\in R[\lambda].
\]

Since $K\otimes_R\varepsilon$ is surjective, we may choose bases of $K\otimes_R F$ and $K\otimes_R M$ such that the matrix of $K\otimes_R\varepsilon$ with respect to these bases is $\begin{pmatrix}O&E_r\end{pmatrix}$. Let $C$ and $D$ be the matrices of $K\otimes_R\delta$ and $K\otimes_R\widetilde\delta$ with respect to these bases, respectively. Write $D=\begin{pmatrix}D_{11}&D_{12}\\D_{21}&D_{22}\end{pmatrix}$, 
where $D_{11}\in\operatorname{Mat}_{m-r}(K)$ and $D_{22}\in\operatorname{Mat}_r(K)$. By the commutativity of the diagram, we have
\[
 \begin{pmatrix}O&E_r\end{pmatrix}
 \begin{pmatrix}D_{11}&D_{12}\\D_{21}&D_{22}\end{pmatrix}
 =C\begin{pmatrix}O&E_r\end{pmatrix}.
\]
Thus $D_{21}=O$ and $D_{22}=C$, that is, $D=\begin{pmatrix}D_{11}&D_{12}\\ O&C\end{pmatrix}$. It follows that
\[
\Phi_{K\otimes_R\widetilde\delta}(\lambda)=\Phi_D(\lambda)=\Phi_{D_{11}}(\lambda)\Phi_C(\lambda)
 =\Phi_{D_{11}}(\lambda)\Phi_{K\otimes_R\delta}(\lambda).
\]
Since $\Phi_{K\otimes_R\widetilde\delta}(\lambda)=\Phi_{\widetilde\delta}(\lambda)\in R[\lambda]$ and its factors $\Phi_{D_{11}}(\lambda)$, $\Phi_{K\otimes_R\delta}(\lambda)$ are monic in $K[\lambda]$, Lemma~\ref{lem:monic-factors} gives $\Phi_{D_{11}}(\lambda),\Phi_{K\otimes_R\delta}(\lambda)\in R[\lambda]$.

By Lemma~\ref{lem:graded-free-charpoly}, $\Phi_{\widetilde\delta}(\lambda)$ is homogeneous of degree $m$. Since $R[\lambda]$ is a graded domain, both factors $\Phi_{D_{11}}(\lambda)$, $\Phi_{K\otimes_R\delta}(\lambda)$ of $\Phi_{\widetilde\delta}(\lambda)$ are also homogeneous. Since $\Phi_{K\otimes_R\delta}(\lambda)$ contains the term $\lambda^r$, it follows that $\Phi_{K\otimes_R\delta}(\lambda)$ is homogeneous of degree $r$.
\end{proof}

\begin{thm}[{cf.~\cite[Proposition~6]{V2}}]\label{CH}
Let $R=\bigoplus_{n\ge0}R_n$ be a graded integrally closed domain, and put $R_+=\bigoplus_{n>0}R_n$. Let $M$ be a finitely generated graded torsionfree $R$-module of rank $r>0$, and let $\delta:M(-1)\to M$ be a graded $R$-homomorphism. Then $\operatorname{Im}(\delta^r)\subseteq R_+M$, where we regard $\delta$ as an $R$-endomorphism of $M$ by forgetting the grading.
\end{thm}

\begin{proof}
Let $K$ be the fraction field of $R$, and write $\Phi_{K\otimes_R\delta}(\lambda)=\lambda^r+c_1\lambda^{r-1}+\cdots+c_r$. 
By Proposition~\ref{prop:graded-charpoly}, we have $c_i\in R_i$ for $1\le i\le r$. On the other hand, Lemma~\ref{CHlem} gives
\[
 (K\otimes_R\delta)^r+c_1(K\otimes_R\delta)^{r-1}+\cdots+c_r\operatorname{id}_{K\otimes_R M}=0.
\]
Applying this equality to $1\otimes u$ for $u\in M$, we obtain $1\otimes\Big(\delta^r(u)+c_1\delta^{r-1}(u)+\cdots+c_ru\Big)=0$. Since $M$ is torsionfree, it follows that $\delta^r(u)=-\sum_{i=1}^r c_i\delta^{r-i}(u)\in R_+M$. 
\end{proof}


\end{document}